\documentclass[11pt]{amsart}

\usepackage[a4paper,margin=30mm]{geometry}

\usepackage{amssymb,mathtools}
\usepackage{mathrsfs}

\usepackage{tikz-cd}

\usepackage{xcolor}
\usepackage[
  colorlinks=true,
  linkcolor=blue,
  citecolor=blue,
  urlcolor=blue
]{hyperref}

\usepackage[msc-links,backrefs]{amsrefs}

\usepackage[a4paper,margin=30mm]{geometry}

\usepackage{amssymb,mathtools}
\usepackage{mathrsfs}

\usepackage{tikz-cd}

\usepackage{xcolor}
\usepackage[
  colorlinks=true,
  linkcolor=blue,
  citecolor=blue,
  urlcolor=blue
]{hyperref}
\usepackage[msc-links,backrefs]{amsrefs}

\title[Free crossed modules, Schur covers, and associated groups of quandles]{
Free crossed modules, Schur covers, \\ and associated groups of quandles}

\author{Toshiyuki Akita}
\address{Department of Mathematics, Faculty of Science, Hokkaido University,
Sapporo, 060-0810 Japan}
\email{akita@math.sci.hokudai.ac.jp}

\author{Yuki Yamashina}
\address{Department of Mathematics, Graduate School of Science, Hokkaido University,
Sapporo, 060-0810 Japan}
\email{yamashina.yuki.t0@elms.hokudai.ac.jp}


\numberwithin{equation}{section}

\theoremstyle{plain}
\newtheorem{thm}{Theorem}[section]
\newtheorem{lem}[thm]{Lemma}
\newtheorem{pro}[thm]{Proposition}
\newtheorem{cor}[thm]{Corollary}

\theoremstyle{definition}

\newtheorem{eg}[thm]{Example}

\theoremstyle{remark}
\newtheorem{rem}[thm]{Remark}

\newcommand{\Ab}{\mathrm{ab}}
\newcommand{\Z}{\mathbb{Z}}

\newcommand{\XMod}{\mathsf{XMod}}

\newcommand{\conjf}{\mathscr C}

\DeclareMathOperator{\As}{As}
\DeclareMathOperator{\Aut}{Aut}

\DeclareMathOperator{\Ext}{Ext}
\DeclareMathOperator{\Hom}{Hom}
\DeclareMathOperator{\id}{id}
\DeclareMathOperator{\Image}{Im}
\DeclareMathOperator{\Inn}{Inn}
\DeclareMathOperator{\Ker}{Ker}
\DeclareMathOperator{\Orb}{Orb}

\begin{document}

\begin{abstract}
Let $\partial\colon C\to G$ be a projective crossed
$G$-module, and put $N\coloneqq\Image\partial$.
Regard $\partial$ as a surjection $C\to N$, and set
$A\coloneqq\Ker(\partial_{\Ab}\colon C_{\Ab}\to N_{\Ab})$.
We prove that $A$ is free abelian and
\[
\Ker\partial\cong H_2(N)\oplus A.
\]
This extends a result of Huebschmann.
Pushouts of the central extension
\[
0\to\Ker\partial\to C\xrightarrow{\partial}N\to1
\]
along suitable surjections
$\Ker\partial\to H_2(N)$ yield Schur covers of $N$,
and every equivalence class of Schur covers of $N$
is obtained in this way.
When $\partial$ is free, we give necessary and
sufficient conditions for the associated group of
the quandle determined by a basis of $\partial$
to be isomorphic to the pushout of this central
extension along the canonical surjection
$\Ker\partial\to A$.
Finally, we apply these results to Coxeter-type
quotients of groups admitting Wirtinger presentations.
\end{abstract}

\maketitle

\section{Introduction}
Crossed modules, introduced by J.~H.~C. Whitehead in his study
of low-dimensional homotopy groups
\cites{MR0004123,MR0017537,MR0030760}, play a substantial role
in several fields of mathematics, including homotopy theory,
combinatorial group theory, Lie theory, and mathematical physics.
Whitehead also introduced free crossed modules~\cite{MR0030760}.
A fundamental example is given by the following theorem:

\begin{thm}[Whitehead~\cites{MR0017537, MR0030760}]
\label{thm:Whitehead:free}
For a pair of path-connected spaces $(X,A)$, the boundary map
\[
\partial\colon\pi_2(X,A)\to\pi_1(A)
\]
is a crossed module. Moreover, if $X$ is obtained from $A$
by attaching $2$-cells, then $\partial$ is a free crossed module
with the attached $2$-cells as a basis.
\end{thm}

Huebschmann~\cite{MR2876254} studied in detail a free crossed
module $\partial\colon C_n\to B_n$ over the braid group $B_n$.
An explicit presentation of $C_n$ was subsequently obtained
by Akita--Kawasaki--Satoh~\cite{akita-kawasaki-satoh}*{Theorem~1}.
In his study of free crossed modules over braid groups,
Huebschmann used Whitehead's theorem above to prove that if
$\partial\colon C\to G$ is a surjective free crossed module
such that $\partial_{\Ab}\colon C_{\Ab}\to G_{\Ab}$ is an
isomorphism, then $\partial$ fits into the central extension
\[
0\to H_2(G)\to C\xrightarrow{\partial}G\to1.
\]
This central extension is a Schur cover of $G$
\cite{MR2876254}*{Theorems~4.1 and 7.1}.
The notion of Schur covers goes back to Schur's work
on projective representations of finite groups
\cites{MR1580631,MR1580715}.
Schur covers play an important role in representation
theory and group theory, providing a link between
projective representations, central extensions,
and group homology.

The primary motivation for this work is to understand the
kernel of a projective crossed $G$-module without assuming
that the boundary map is surjective or that the induced
homomorphism $\partial_{\Ab}\colon C_{\Ab}\to G_{\Ab}$
is an isomorphism.
Our first main result gives a precise description of this kernel.

\begin{thm}[Theorem~\ref{thm:kernel-projective}]
\label{thm:intro-A}
Let $\partial\colon C\to G$ be a projective crossed
$G$-module, and put
$N\coloneqq\Image\partial$.
Then $\Ker(\partial_{\Ab}\colon C_{\Ab}\to N_{\Ab})$
is a free abelian group, and
\[
\Ker\partial\cong H_2(N)\oplus\Ker(\partial_{\Ab}\colon C_{\Ab}\to N_{\Ab}).
\]
%Consequently, $\partial\colon C\to N$ fits into a
%central extension of the form
%\[
%0\to H_2(N)\oplus\Ker(\partial_{\Ab}\colon C_{\Ab}\to N_{\Ab})
%\to C\xrightarrow{\partial}N\to1.
%\]
\end{thm}

When $\partial$ is surjective and $\partial_{\Ab}$ is an
isomorphism, the additional summand vanishes, recovering
Huebschmann's result.
Moreover, the proof of Theorem~\ref{thm:intro-A} gives
an alternative proof of the Ellis--Porter formula
\cite{MR0825179}:
\[
H_2(N)\cong\Ker\partial\cap[C,C].
\]

We next use this kernel decomposition to construct
Schur covers by means of pushouts of central extensions.
Consider the central extension
\begin{equation}\label{eq:intro-cent-ext}
0\to\Ker\partial\to C
\xrightarrow{\partial}N\to1.
\end{equation}
The pushout of \eqref{eq:intro-cent-ext} along a surjective
homomorphism $p\colon\Ker\partial\to H_2(N)$
yields the following commutative diagram:
\[
\begin{tikzcd}
0 \arrow[r] &
\Ker\partial
\arrow[r] \arrow[d, two heads, "p"'] &
C
\arrow[r, "\partial"]
\arrow[d, two heads] &
N
\arrow[r] \arrow[d, equals] &
1
\\
0 \arrow[r] &
H_2(N)
\arrow[r] &
C_p
\arrow[r, "\partial_p"] &
N
\arrow[r] &
1
\end{tikzcd}
\]
We show that suitable pushouts yield all equivalence
classes of Schur covers of $N$.

\begin{thm}[Corollary~\ref{cor:projective-Schur}]
\label{thm:intro-B}
For a suitable surjective homomorphism
$p\colon\Ker\partial\to H_2(N)$,
the pushout of \eqref{eq:intro-cent-ext} along $p$
is a Schur cover of $N$.
Moreover, every Schur cover of $N$ is equivalent
to one obtained in this way.
\end{thm}

Quandles were introduced independently by Joyce and
Matveev in their studies of knot theory
\cites{MR0638121,MR0672410}.
Quandles also arise in the study of set-theoretic
solutions of the Yang--Baxter equation and in the
classification of pointed Hopf algebras.
A basis of a free crossed module canonically determines a quandle.
Our third main result reveals that the associated group
of this quandle can arise as a pushout of the central
extension determined by the free crossed module.
We give necessary and sufficient conditions for this
to happen (Theorem~\ref{thm:quandle-criterion}).
We apply this criterion to Lebed's construction of
Coxeter-type quotients of groups admitting Wirtinger
presentations~\cite{MR5124078}.
We also study the associated groups and Schur covers
of Coxeter-type quotients of braid groups
(Section~\ref{sec:Coxeter-type-quotients}).

The paper is organized as follows.
Section~\ref{sec:crossed-modules} provides preliminaries
on crossed modules.
Sections~\ref{sec:kernel-projective} and
\ref{sec:Schur-over} contain our results on projective
crossed modules and Schur covers, respectively.
In Section~\ref{sec:pushouts-quandles}, we study free
crossed modules and associated groups of quandles.
Finally, Section~\ref{sec:Coxeter-type-quotients} discusses
Lebed's construction of Coxeter-type quotients of groups
admitting Wirtinger presentations and its application
to braid groups.

\subsection*{Notation}
For a group $G$, its abelianization is denoted by
$G_{\Ab}\coloneqq G/[G,G]$.
For a group $G$ and $g\in G$,
the coset $g[G,G]\in G_{\Ab}$ is abbreviated as
$g\bmod[G,G]$.
A group homomorphism $f\colon G\to H$ induces
a homomorphism $f_{\Ab}\colon G_{\Ab}\to H_{\Ab}$.
The notation $H_n(G)$ stands for the integral homology
group of $G$.

\section{Crossed modules}\label{sec:crossed-modules}
\subsection{Crossed modules}

A \emph{crossed module} consists of a group homomorphism
$\partial\colon C\to G$
and a right action of $G$ on $C$ by group automorphisms satisfying
\begin{enumerate}
\item
$\partial(c\cdot g)=g^{-1}(\partial c)g$ \quad$(c\in C,g\in G)$,
\item
$c_{1}\cdot\partial(c_{2})=c_{2}^{-1}c_{1}c_{2}$ \quad$(c_{1},c_{2}\in C)$.
\end{enumerate}
The homomorphism $\partial$ is called the \emph{boundary map}. 
The first identity expresses the $G$-equivariance of
$\partial$, where $G$ acts on itself by conjugation.
The identities in (2) are called the \emph{Peiffer identities}. 
A crossed module with codomain $G$ will be called a \emph{crossed $G$-module}.
A crossed module $\partial\colon C\to G$ satisfies the following properties.
\begin{enumerate}
\item
$N\coloneqq\Image\partial$ is a normal subgroup of $G$.
\item
$A\coloneqq\Ker\partial$ is a central subgroup of $C$. 
Hence there is a central extension
\[
0\to A\to C\xrightarrow{\partial} N\to 1.
\]
\item
The $G$-action on $C$ induces a $G/N$-action on $A$ and $C_\Ab$. %by automorphisms.
Consequently, $A$ and $C_\Ab$ are right $\Z[G/N]$-modules.
\end{enumerate}

A \emph{morphism of crossed modules}
\[
(\alpha,\beta)\colon (\partial \colon C \to G) \to (\delta \colon D \to H)
\]
is a pair of group homomorphisms
$\alpha \colon C \to D$ and $\beta \colon G \to H$
such that the following diagram commutes:
\begin{equation}\label{eq:morphism}
\begin{tikzcd}
C \times G \arrow[r, ""] \arrow[d, "\alpha \times \beta"'] &
C \arrow[r, "\partial"] \arrow[d, "\alpha"'] &
G \arrow[d, "\beta"'] \\
D \times H \arrow[r, ""] &
D \arrow[r, "\delta"] &
H
\end{tikzcd}
\end{equation}
The horizontal maps on the left are the corresponding group actions. 
A morphism $(\alpha,\beta)$ is an \emph{isomorphism} if both $\alpha$ and $\beta$ are group isomorphisms. 
%In this case $(\alpha^{-1},\beta^{-1})$ is also a morphism of crossed modules and is the inverse of $(\alpha,\beta)$.
The category of crossed modules is denoted by $\XMod$.
A morphism of crossed $G$-modules is a morphism of crossed
modules over $\id_G$, namely, a morphism of the form
\[
(\alpha,\id_G)\colon
(\partial\colon C\to G)\to(\delta\colon D\to G).
\]
We denote the category of crossed $G$-modules by $\XMod_G$
and abbreviate such a morphism to $\alpha\colon C\to D$
in $\XMod_G$.

\subsection[Free and projective crossed G-modules]
{Free and projective crossed \texorpdfstring{$G$}{G}-modules}

A crossed $G$-module $\partial\colon C\to G$ is \emph{projective} if it is a projective object in
the category $\XMod_G$. 
Namely, for every surjective morphism $p\colon C_1\twoheadrightarrow C_2$ in $\XMod_G$ 
and every morphism $\phi\colon C\to C_2$ in $\XMod_G$, 
there exists a morphism $\psi\colon C\to C_1$ in $\XMod_G$ such that $\phi=p\circ\psi$:
\[
\begin{tikzcd}
                                                       & C_1 \arrow[d, "p", two heads] \\
C \arrow[r, "\phi"'] \arrow[ru, "\exists\psi", dashed] & C_2                          
\end{tikzcd}
\]

Now let $\partial\colon C\to G$ be a crossed module
and let $\{c_s\}_{s\in S}$ be an indexed subset of $C$.
Then $\partial\colon C\to G$ is a \emph{free crossed module}
with basis $\{c_s\}_{s\in S}$
if the following universal property holds.
For every crossed module
$\delta\colon D\to H$ with an indexed family $\{d_s\}_{s\in S}$
and every group homomorphism
$\beta\colon G\to H$ satisfying
$\delta(d_s)=\beta(\partial c_s)$ $(s\in S)$,
there exists a unique group homomorphism
$\alpha\colon C\to D$ such that $\alpha(c_s)=d_s$ $(s\in S)$
and $(\alpha,\beta)$ is a morphism in $\XMod$.
\[
\begin{tikzcd}%[column sep=normal, row sep=large]
c_s \arrow[d, maps to, "\alpha"']
    \arrow[r, phantom, "\in" description]
  &[-1.5em] C \arrow[r, "\partial"] \arrow[d, "\alpha"']
  & G \arrow[d, "\beta"] \\
d_s \arrow[r, phantom, "\in" description]
  &[-1em] D \arrow[r, "\delta"]
  & H
\end{tikzcd}
\]
When $H=G$ and $\beta=\id_G$, this gives a
\emph{free crossed $G$-module} in $\XMod_G$
with basis $\{c_s\}_{s\in S}$.
Moreover, a free crossed $G$-module
$\partial\colon C\to G$ with basis $\{c_s\}_{s\in S}$
is uniquely determined, up to isomorphism of crossed
$G$-modules, by the map
\[
S\to G,\quad s\mapsto\partial c_s.
\]
Free crossed $G$-modules are clearly projective.
On the other hand, freeness as a crossed $G$-module
is equivalent to freeness as a crossed module.
In fact, the following proposition holds, whose proof can be found in
Akita--Takase \cite{AkitaTakase2026}. %*{Section~2}.

\begin{pro}\label{pro:two-freeness}
Let $\partial\colon C\to G$ be a crossed module with an indexed subset $\{c_s\}_{s\in S}$ of $C$.
Then $\partial\colon C\to G$ is a free crossed module with basis $\{c_s\}_{s\in S}$
if and only if it is a free crossed $G$-module with basis $\{c_s\}_{s\in S}$.
\end{pro}

\subsection{Ratcliffe's criteria}

Ratcliffe~\cite{MR0579810} obtained the following characterizations
of projective and free crossed $G$-modules.
Given a crossed $G$-module $\partial\colon C\to G$, 
let $N\coloneqq\Image\partial$ as before.

\begin{thm}[\cite{MR0579810}*{Theorem 4.1}]\label{thm:Ratcliffe}
A crossed $G$-module $\partial\colon C\to G$ is projective
if and only if the following two conditions hold.
\begin{enumerate}
\item $C_\Ab$ is a projective $\Z[G/N]$-module.
\item $\partial_*\colon H_2(C)\to H_2(N)$ is the zero map.
\end{enumerate}
\end{thm}

\begin{thm}[\cite{MR0579810}*{Theorem 2.2}]\label{thm:Ratcliffe-free}
Let $\partial\colon C\to G$ be a crossed $G$-module,
and let $\{c_s\}_{s\in S}$ be an indexed subset of $C$. 
Then $\partial\colon C\to G$ is a free crossed $G$-module with basis $\{c_s\}_{s\in S}$ 
if and only if the following three conditions hold.
\begin{enumerate}
\item $C_\Ab$ is a free $\Z[G/N]$-module with basis $\{c_s\bmod[C,C]\}_{s\in S}$.
\item $N$ is the normal closure of $\{\partial c_s\}_{s\in S}$ in $G$.
\item $\partial_*\colon H_2(C)\to H_2(N)$ is the zero map.
\end{enumerate}
\end{thm}

\begin{eg}
Let $G$ be a nontrivial perfect group and let
\[
0\to H_{2}(G)\to C\xrightarrow{\partial} G\to 1
\]
be its universal central extension.
Since $H_1(C)=H_2(C)=0$,
it follows from Theorem~\ref{thm:Ratcliffe} that
$\partial\colon C\to G$ is a projective crossed $G$-module.
On the other hand, by Theorem~\ref{thm:Ratcliffe-free},
$\partial\colon C\to G$ is not free,
since $C_{\Ab}=0$ and $G\ne1$.
\end{eg}

We refer the reader to Brown--Higgins--Sivera \cite{MR2841564} and
Wagemann \cite{MR4368859} for further details of crossed modules.

\section{Kernel of projective crossed \texorpdfstring{$G$}{G}-modules}
\label{sec:kernel-projective}

\begin{thm}\label{thm:kernel-projective}
Let $\partial\colon C\to G$ be a projective crossed
$G$-module, and put
$A\coloneqq\Ker\partial$ and $N\coloneqq\Image\partial$.
Regard $\partial$ as a homomorphism $C\to N$ by restricting
its codomain, and use the same notation for this homomorphism.
Then, as abelian groups,
\[
A\cong H_2(N)\oplus\Ker(\partial_\Ab\colon C_\Ab\to N_\Ab).
\]
\end{thm}

\begin{proof}
By Theorem~\ref{thm:Ratcliffe}, the homomorphism
$\partial_*\colon H_2(C)\to H_2(N)$ is zero.
Hence the five-term exact sequence associated with the central extension
\[0\to A\to C\xrightarrow{\partial} N\to 1\]
gives the exact sequence:
\begin{equation}\label{eq:five-term}
0\to H_2(N)\xrightarrow{\delta} A
\to H_1(C)\xrightarrow{\partial_*} H_1(N)\to 0
\end{equation}
This gives the following exact sequence:
\begin{equation}\label{eq:free-CM-exact}
0\to H_2(N)\xrightarrow{\delta} A\to \Ker(H_1(C)\xrightarrow{\partial_*} H_1(N))\to 0
\end{equation}
Since $H_1(C)=C_\Ab$ is a projective
$\Z[G/N]$-module, it is free as an abelian group.
Hence its subgroup
$\Ker(\partial_*\colon H_1(C)\to H_1(N))
=\Ker(\partial_\Ab\colon C_\Ab\to N_\Ab)$
is also free abelian.
Therefore, \eqref{eq:free-CM-exact} splits, and
\[
A\cong H_2(N)\oplus \Ker(\partial_\Ab\colon C_\Ab \to N_\Ab).
\qedhere
\]
\end{proof}

\begin{cor}\label{cor:Huebschmann-1}
Under the assumption of Theorem~\ref{thm:kernel-projective}, if
$\partial_\Ab\colon C_\Ab\to N_\Ab$ is an isomorphism,
then $\partial\colon C\to N$ fits into the central extension
\[
0\to H_2(N)\xrightarrow{\delta}C\xrightarrow{\partial}N\to1.
\]
\end{cor}

\begin{rem}
Huebschmann proved Corollary~\ref{cor:Huebschmann-1}
under the additional assumption that $\partial\colon C\to G$ is a
surjective free crossed module
 \cite{MR2876254}*{Theorem 4.1}.
Theorem~\ref{thm:kernel-projective} generalizes
his result. Huebschmann's proof is based on
Whitehead's theorem~\ref{thm:Whitehead:free}
and is quite different from the argument in this paper.
\end{rem}

The proof of Theorem~\ref{thm:kernel-projective}
also gives an alternative proof of the following
result of Ellis--Porter. Their proof uses Hopf's formula.

\begin{thm}[Ellis--Porter \cite{MR0825179}]\label{thm:Ellis-Porter}
Let $\partial\colon C\to G$ be a projective crossed $G$-module.
With the above notation, the connecting homomorphism
$\delta\colon H_2(N)\to A$ induces an isomorphism:
\begin{equation}\label{eq:Ellis-Porter}
H_{2}(N)\cong A\cap [C,C]
\end{equation}
\end{thm}

\begin{proof}
By \eqref{eq:five-term},
$
\delta\colon H_2(N)\to\Image\,\delta=\Ker(A\to C_{\Ab})
$
is an isomorphism.
Here, the homomorphism $A\to C_\Ab$ is the composite
of the inclusion $A\hookrightarrow C$ and the canonical
projection $C\twoheadrightarrow C_\Ab$.
Thus
\[
\Ker(A\to C_{\Ab})=A\cap[C,C].
\qedhere
\]
\end{proof}

\section{Schur covers}\label{sec:Schur-over}

Let $N$ be a group. Consider the central extension:
\begin{equation}\label{eq:Schur-cover}
0\to H_2(N)\to E\to N\to1
\end{equation}
Let $e\in H^2(N;H_2(N))$ be its extension class.
The universal coefficient theorem gives the exact sequence:
\[
0\to\Ext^1_{\Z}(H_1(N),H_2(N))\to H^2(N;H_2(N))
\xrightarrow{\Phi}\Hom(H_2(N),H_2(N))\to 0
\]
The central extension~\eqref{eq:Schur-cover} is called
a \emph{Schur cover} of $N$ if the homomorphism $\Phi$
in this sequence satisfies $\Phi(e)=\id_{H_2(N)}$.
Two Schur covers of $N$ are equivalent if they are
equivalent as central extensions of $N$ by $H_2(N)$.

Schur covers are not unique up to equivalence in general.
For example, the symmetric group $\mathfrak S_n$ $(n\geq4)$
has two equivalence classes of Schur covers 
(see Akita--Kawasaki--Satoh \cite{akita-kawasaki-satoh}*{Section~2.1} for instance).
The Schur cover of $N$ is unique up to equivalence
if and only if
$\Ext^1_{\Z}(H_1(N),H_2(N))=0$.
In particular, this holds if $H_1(N)$ is free abelian.
For further details on Schur covers,
see Beyl--Tappe~\cite{MR0681287} and
Karpilovsky~\cite{MR1200015}.

\begin{rem}
In the literature, a Schur cover of $N$ is defined as
a stem extension
$0\to A\to E\to N\to 1$
such that $A\cong H_2(N)$.
If $H_2(N)$ is finitely generated, then the two definitions agree.
\end{rem}

For a central extension $0\to A\to E\to N\to 1$,
let $\delta\colon H_2(N)\to A$ be the connecting homomorphism
in the five-term exact sequence
\[
H_2(E)\to H_2(N)\xrightarrow{\delta} A\to E_\Ab \to N_\Ab \to 0
\]
associated with the extension.

\begin{thm}[Eckmann--Hilton--Stammbach \cite{MR0311795}*{Theorem 2.2}]
\label{thm:EHS}
Consider the central extension:
\[
0\to A\to E\to N\to1
\]
and let $e\in H^2(N;A)$ be its extension class.
Then the homomorphism in the universal coefficient theorem
\[
\Phi\colon H^2(N;A)\to\Hom(H_2(N),A)
\]
satisfies $\Phi(e)=\delta$.
\end{thm}

Suppose that $\delta$ admits a retraction
$r\colon A\to H_2(N)$.
We consider the pushout of the given central extension
along $r$.
The following theorem shows that the resulting
central extension is a Schur cover of $N$.

\begin{thm}
\label{thm:Schur-pushout}
Let $0\to A\to E\to N\to1$ be a central extension,
and suppose that the connecting homomorphism
$\delta\colon H_2(N)\to A$ is a split monomorphism.
Then the pushout along any retraction
$r\colon A\to H_2(N)$ of $\delta$
is a Schur cover of $N$.
\end{thm}

\begin{proof}
Let $e\in H^2(N;A)$ be the extension class
of the central extension. The extension class of the
pushout is $r_*(e)$. By Theorem~\ref{thm:EHS} and
the naturality of the universal coefficient theorem,
\[
\Phi(r_*(e))=r\circ\Phi(e)=r\circ\delta=\id_{H_2(N)}.
\]
Therefore, the pushout along $r$ is a Schur cover of $N$.
\end{proof}

Put $H\coloneqq H_2(N)$. The equivalence classes of
Schur covers of $N$ are in bijection with
$\Phi^{-1}(\id_H)$, where
\[
\Phi\colon H^2(N;H)\to\Hom(H,H)
\]
is the homomorphism in the universal coefficient theorem.
The universal coefficient theorem gives the exact sequence:
\[
0\to\Ext^1_{\Z}(H_1(N),H)
\to H^2(N;H)
\xrightarrow{\Phi}\Hom(H,H)\to0
\]
Hence this set is a torsor over
$\Ext^1_{\Z}(H_1(N),H)$.
This description of the equivalence classes of
Schur covers is known
(see Stammbach~\cite{MR0382477}*{Proposition V.5.3},
Beyl--Tappe~\cite{MR0681287}*{Proposition II.3.2},
Bekka--de la Harpe~\cite{MR3062862}*{Section 9} for instance).
Theorem~\ref{thm:Schur-pushout} gives a construction
of Schur covers by pushouts along suitable retractions.
The next theorem shows that, under the additional
assumptions that $\delta$ is a split monomorphism
and $E_\Ab$ is free abelian, every equivalence class
of Schur covers of $N$ is obtained in this way.

\begin{thm}
\label{thm:all-Schur-covers}
Let
\[
0\to A\to E\to N\to1
\]
be a central extension, and suppose that the connecting
homomorphism $\delta\colon H_2(N)\to A$ is a split monomorphism
and that $E_\Ab$ is free abelian.
Then every Schur cover of $N$ is equivalent to the
pushout along a suitable retraction
$r\colon A\to H_2(N)$ of $\delta$.
\end{thm}

\begin{proof}
Put $H\coloneqq H_2(N)$ and
$K\coloneqq\Ker(E_\Ab\to N_\Ab)$.
Let $q\colon A\to K$ be the homomorphism induced
by the composite $A\hookrightarrow E\to E_\Ab$.
The five-term exact sequence gives the following exact sequence:
\[
0\to H\xrightarrow{\delta}A\xrightarrow{q}K\to0
\]
Fix a retraction $r_0\colon A\to H$.
Then every retraction has a unique expression of the form:
\[
r_u=r_0+u\circ q,\quad u\in\Hom(K,H)
\]
Let $e\in H^2(N;A)$ be the extension class
of the original central extension. Then
\[
(r_u)_*(e)-(r_0)_*(e)=u_*\bigl(q_*(e)\bigr).
\]
Since $\Phi(q_*(e))=q\circ\delta=0$,
the class $q_*(e)$ corresponds to an element of
$\Ext^1_{\Z}(N_\Ab,K)$.
The middle group of the pushout along $q$ is
$E/\delta(H)$. Since $\delta(H)=A\cap[E,E]$,
the corresponding extension of abelian groups is given by:
\begin{equation}\label{eq:abelian-extension}
0\to K\to E_\Ab\to N_\Ab\to0
\end{equation}
Since $E_\Ab$ is free abelian, the following sequence is exact:
\[
\Hom(E_\Ab,H)\to\Hom(K,H)
\to\Ext^1_{\Z}(N_\Ab,H)\to0
\]
Hence, as $u$ varies, $u_*(q_*(e))$ ranges
over all elements of $\Ext^1_{\Z}(N_\Ab,H)$.
On the other hand, by Theorem~\ref{thm:Schur-pushout},
$(r_0)_*(e)$ is the extension class of a Schur cover,
and the set of extension classes of Schur covers is
$\Phi^{-1}(\id_H)$.
Thus every Schur cover is equivalent to a pushout
along some $r_u$.
Moreover, by the exact sequence above, the necessary
and sufficient condition for $r_u$ and $r_v$ to give
equivalent Schur covers is the following:
\[
u-v\in\Image\bigl(\Hom(E_\Ab,H)\to\Hom(K,H)\bigr).
\]
Consequently, the set of equivalence classes of
Schur covers is a torsor over
$\Ext^1_{\Z}(N_\Ab,H)$.
\end{proof}

\begin{cor}\label{cor:projective-Schur}
Let $\partial\colon C\to G$ be a projective crossed
$G$-module, and put
$A\coloneqq\Ker\partial$ and $N\coloneqq\Image\partial$.
Consider the central extension:
\[
0\to A\to C\xrightarrow{\partial}N\to1
\]
Its connecting homomorphism
$\delta\colon H_2(N)\to A$ is a split monomorphism.
Moreover, the pushout along any retraction
$r\colon A\to H_2(N)$ of $\delta$ is a Schur cover
of $N$. Conversely, every Schur cover of $N$ is
equivalent to a pushout along a suitable retraction.
\end{cor}

\begin{proof}
The proof of Theorem~\ref{thm:kernel-projective}
shows that $\delta$ is a split monomorphism.
By Ratcliffe's criterion
(Theorem~\ref{thm:Ratcliffe}), $C_\Ab$ is a projective
$\Z[G/N]$-module and hence free as an abelian group.
The result follows from Theorems~\ref{thm:Schur-pushout}
and~\ref{thm:all-Schur-covers}.
\end{proof}

\begin{cor}\label{cor:Hueb-Schur-cover}
With the notation of Corollary~\ref{cor:projective-Schur},
the central extension $0\to A\to C\to N\to 1$ is a
Schur cover of $N$ if and only if
$\partial_\Ab\colon C_\Ab\to N_\Ab$ is an isomorphism.
\end{cor}

\begin{rem}
Huebschmann~\cite{MR2876254}*{Theorem~7.1}
proved the if part of Corollary~\ref{cor:Hueb-Schur-cover}
under the assumption that $\partial\colon C\to G$ is
a surjective free crossed module.
\end{rem}

\section{Pushouts and associated groups of quandles}\label{sec:pushouts-quandles}

\subsection{Quandles}

A \emph{quandle} $Q=(Q,\ast)$ is a set $Q$ equipped with a binary operation
$(x,y)\mapsto x\ast y$ satisfying the following axioms.
\begin{enumerate}
\item $x\ast x=x\quad (x\in Q)$.
\item For each $x\in Q$, the map
$S_x\colon Q\to Q$ defined by $S_x(y)=y\ast x$ is bijective.
\item $(x\ast y)\ast z=(x\ast z)\ast(y\ast z)
\quad (x,y,z\in Q)$.
\end{enumerate}
A \emph{morphism of quandles} is a map $f\colon Q_1\to Q_2$
such that $f(x\ast y)=f(x)\ast f(y)$.
Let $\Aut(Q)$ be the \emph{automorphism group} of $Q$,
and let $\Inn(Q)$ be the \emph{inner automorphism group} of $Q$,
the subgroup of $\Aut(Q)$ generated by $S_x$ $(x\in Q)$.
We use the convention that $(fg)(x)=g(f(x))$
for $f,g\in\Aut(Q)$ and $x\in Q$.
Then $\Inn(Q)$ acts on $Q$ from the right by
\[
x\cdot f\coloneqq f(x)\quad
(x\in Q,\ f\in\Inn(Q)).
\]
The set of orbits is denoted by $\Orb(Q)$.
The \emph{associated group} $\As(Q)$ of a quandle $Q$ is defined by
\[
\As(Q)\coloneqq
\langle e_x\ (x\in Q)\mid
e_{x\ast y}=e_y^{-1}e_xe_y\ (x,y\in Q)\rangle.
\]
It is known that
$
\As(Q)_{\Ab}\cong\Z[\Orb(Q)]$,
where $\Z[\Orb(Q)]$ denotes the free abelian group
with basis $\Orb(Q)$.
The assignment $e_x\mapsto S_x$ $(x\in Q)$
induces a canonical surjective homomorphism $\As(Q)\to\Inn(Q)$, 
and $\As(Q)$ acts on $Q$ from the right through
$\As(Q)\to\Inn(Q)$. Equivalently,
\[
x\cdot e_y\coloneqq x\ast y\quad (x,y\in Q).
\]
The following example gives a quandle that plays
an essential role in this paper.
\begin{eg}\label{eg:conj-quandle}
A group $G$ becomes a quandle with the operation
$g\ast h\coloneqq h^{-1}gh$ $(g,h\in G)$.
This quandle is called the \emph{conjugation quandle}
of $G$ and is denoted by $\operatorname{Conj}(G)$.
More generally, for a subset $X\subset G$,
\[
X^G\coloneqq \bigcup_{g\in G}g^{-1}Xg\subset\operatorname{Conj}(G)
\]
is a subquandle of $\operatorname{Conj}(G)$ under the same operation.
\end{eg}
For further details on quandle theory in general, and for
background on the topics discussed in Section~5.1, we
refer the reader to
Bardakov--Elhamdadi--Singh~\cite{arXiv:2506.23175}
and Nosaka~\cite{nosaka-book}.

\subsection{Pushouts}\label{subsec:pushout}

Let $\partial\colon C\to G$ be a free crossed module
with basis $\{c_s\}_{s\in S}$, and put $N\coloneqq\Image\partial$
and $K\coloneqq\Ker(\partial_{\Ab}\colon C_{\Ab}\to N_{\Ab})$.
Regarding $\partial$ as a surjective homomorphism $C\to N$,
we have the central extension
\begin{equation}\label{eq:central-ext-free-XMod}
0\to\Ker\partial\to C\xrightarrow{\partial}N\to1.
\end{equation}
Let $q\colon\Ker\partial\to K$ be the homomorphism induced by
$\Ker\partial\hookrightarrow C\to C_{\Ab}$.
The proof of Theorem~\ref{thm:kernel-projective} shows that $q$ is
surjective. In Section~\ref{sec:Schur-over}, we considered the
pushout of \eqref{eq:central-ext-free-XMod} along a retraction
$r\colon\Ker\partial\to H_2(N)$ of $\delta$.
Here, we consider the pushout of \eqref{eq:central-ext-free-XMod}
along the surjection $q\colon\Ker\partial\to K$:
\[
\begin{tikzcd}
0 \arrow[r] & \Ker\partial \arrow[r] \arrow[d, two heads, "q"'] & C \arrow[r,"\partial"] \arrow[d, two heads] & N \arrow[r] \arrow[d, equals] & 1 \\
0 \arrow[r] & K \arrow[r] & C_\partial \arrow[r,"\bar\partial"] & N \arrow[r] & 1
\end{tikzcd}
\]
Since $q$ is surjective, the induced homomorphism $C\to C_\partial$
is surjective with kernel $\Ker q$. Thus it induces a canonical
isomorphism $C/\Ker q\cong C_\partial$.
We identify $C_\partial$ with $C/\Ker q$ and denote the induced
homomorphism by $\bar\partial\colon C_\partial\to N$.
By the definition of $q$ and Theorem~\ref{thm:Ellis-Porter},
$\Ker q=\Ker\partial\cap[C,C]=\delta(H_2(N))$.

We compare this pushout with the associated group of a quandle
naturally obtained from $\partial$.
For $s\in S$, put $x_s\coloneqq\partial(c_s)$ and define
\[
Q_\partial\coloneqq\{x_s\mid s\in S\}^G
=\bigcup_{g\in G}g^{-1}\{x_s\mid s\in S\}g.
\]
By Example~\ref{eg:conj-quandle}, $Q_\partial$ is a subquandle of
$\operatorname{Conj}(G)$.

\begin{lem}\label{lem:conjugation-crossed}
The homomorphism 
\[
\pi\colon\As(Q_\partial)\to G, \quad e_x\mapsto x
\]
is a crossed $G$-module with respect to the right action defined by
$e_x\cdot g\coloneqq e_{g^{-1}xg}$
$(x\in Q_\partial,\ g\in G)$. Moreover, $\Image\pi=N$.
\end{lem}

\begin{proof}
The first assertion follows from Fenn--Rourke~\cite{MR1194995}*{pp.~355--356}.
By Theorem~\ref{thm:Ratcliffe-free}, $N$ is the normal closure of
$\{x_s\}_{s\in S}$ in $G$. Hence $Q_\partial$ generates $N$ as a group.
\end{proof}

The universal property of the free crossed module
$\partial\colon C\to G$ yields a morphism of crossed $G$-modules
$\theta\colon C\to\As(Q_\partial)$, $c_s\mapsto e_{x_s}$.
Since $\theta$ is a morphism of crossed $G$-modules, it is
$G$-equivariant. Thus, for every $s\in S$ and $g\in G$, we have
\[
e_{g^{-1}x_sg}=e_{x_s}\cdot g=\theta(c_s)\cdot g
=\theta(c_s\cdot g)\in\Image\theta.
\]
Since $Q_\partial=\{x_s\mid s\in S\}^G$, every generator of
$\As(Q_\partial)$ is of this form. Therefore, $\theta$ is surjective.

For each $y\in Q_\partial$, the right translation
$S_y\colon x\mapsto x*y=y^{-1}xy$ is given by conjugation by $y$.
Thus the action of $\Inn(Q_\partial)$ on $Q_\partial$ is induced
by conjugation by $\langle Q_\partial\rangle=N$.
Consequently, $\Orb(Q_\partial)$ is the set of $N$-conjugacy classes
in $Q_\partial$. 
Since $\theta$ is surjective, it factors through
$C_\partial=C/\Ker q$ if and only if
$\Ker q\subseteq\Ker\theta$.
Whenever this holds, we denote the induced surjective
homomorphism by
$\overline\theta\colon C_\partial\to\As(Q_\partial)$.
It is an isomorphism if and only if
$\Ker\theta=\Ker q$.
The following theorem gives a criterion for this equality.

\begin{thm}
\label{thm:quandle-criterion}
With the above notation, $\theta$ induces an isomorphism
$\overline\theta\colon C_\partial\to\As(Q_\partial)$
if and only if the following two conditions hold:
\begin{enumerate}
\item The map $\lambda\colon S\times G/N\to\Orb(Q_\partial)$,
$(s,gN)\mapsto(g^{-1}x_sg)^N$, is bijective.
\item The restriction of $\pi$ induces an isomorphism
$[\As(Q_\partial),\As(Q_\partial)]\xrightarrow{\cong}[N,N]$.
\end{enumerate}
Here, $y^N\coloneqq\{n^{-1}yn\mid n\in N\}$ denotes the
$N$-conjugacy class of $y$.
\end{thm}

\begin{proof}
By Theorem~\ref{thm:Ratcliffe-free}, $C_{\Ab}$ is a free
$\Z[G/N]$-module with basis $\{c_s\bmod[C,C]\}_{s\in S}$.
On the other hand, for any quandle $Q$, $\As(Q)_{\Ab}$ is a free
abelian group with basis $\Orb(Q)$.
The homomorphism $\theta_{\Ab}$ sends
$(c_s\bmod[C,C])\cdot gN$ to $(g^{-1}x_sg)^N$.
Consequently, $\theta_{\Ab}$ is an isomorphism if and only if
$\lambda$ is bijective.

Assume that conditions (1) and (2) hold.
By condition (1) and the preceding observation, $\theta_{\Ab}$
is an isomorphism, and hence injective. Thus
$\Ker\theta\subset[C,C]$.
Moreover, $\pi\theta=\partial$ implies
$\Ker\theta\subset\Ker\partial$.
Hence $\Ker\theta\subset\Ker\partial\cap[C,C]=\Ker q$.
For the reverse inclusion, let $h\in\Ker q$.
Since $h\in[C,C]$, its image $\theta(h)$ belongs to the
commutator subgroup of $\As(Q_\partial)$.
Moreover, $\pi(\theta(h))=\partial(h)=1$.
Condition (2) therefore implies $\theta(h)=1$.
Thus $\Ker q\subset\Ker\theta$, and consequently
$\Ker\theta=\Ker q$.
Since $\theta$ is surjective, it induces an isomorphism
\[
\overline\theta\colon C_\partial\to\As(Q_\partial).
\]

Conversely, assume that $\theta$ induces an isomorphism
$\overline\theta\colon C_\partial\to\As(Q_\partial)$.
Then $\Ker\theta=\Ker q$.
Since $\Ker q\subset[C,C]$, the quotient map
$C\to C/\Ker q$ induces an isomorphism
$C_{\Ab}\cong(C/\Ker q)_{\Ab}$.
It follows that $\theta_{\Ab}$ is an isomorphism.
The preceding observation now shows that $\lambda$ is bijective.

It remains to show that $\pi$ induces an isomorphism between
the commutator subgroups of $\As(Q_\partial)$ and $N$.
Since $\theta$ is surjective and
$\Ker\theta=\Ker q\subset[C,C]$, its restriction to $[C,C]$
is surjective onto $[\As(Q_\partial),\As(Q_\partial)]$
and has kernel $\Ker q$.
Hence it induces an isomorphism from $[C,C]/\Ker q$ onto
$[\As(Q_\partial),\As(Q_\partial)]$.
On the other hand, $\partial\colon C\to N$ is surjective,
so its restriction to $[C,C]$ is surjective onto $[N,N]$
and has kernel $\Ker\partial\cap[C,C]=\Ker q$.
Thus it induces an isomorphism from $[C,C]/\Ker q$ onto $[N,N]$.
Since $\pi\theta=\partial$, these isomorphisms show that
the restriction of $\pi$ is an isomorphism.
This proves (1) and (2).
\end{proof}

\section{Coxeter-type quotients}\label{sec:Coxeter-type-quotients}
A group presentation $G=\langle X\mid R\rangle$ is called
a \emph{Wirtinger presentation} if all relations in $R$
are of the form
\[
w^{-1}xw=y\quad (x,y\in X,\ w\in F(X)),
\]
where $F(X)$ is the free group on $X$.
Groups admitting Wirtinger presentations are known
by various names, such as Wirtinger groups \cites{MR4849109,MR0699004},
(orientable) C-groups \cites{Kulikov,MR1307063,MR1392843}, and (word) labelled oriented
graph groups \cites{Howie,MR3349953}.

Now let $G$ be a group with a fixed Wirtinger presentation
$G=\langle X\mid R\rangle$,
and let $\conjf\subset X$ be a complete set of representatives of
$G$-conjugacy classes of elements of $X$.
Given a map
\[
\boldsymbol r\colon\conjf\to\{2,3,4,\ldots\}\cup\{\infty\},
\]
put $\conjf_f\coloneqq
\{x\in\conjf\mid\boldsymbol r(x)<\infty\}$,
and define the quotient group $G(\boldsymbol r)$ of $G$ by
\[
G(\boldsymbol r)\coloneqq
\langle X\mid R\cup\{x^{\boldsymbol r(x)}\mid x\in\conjf_f\}\rangle.
\]
Lebed~\cite{MR5124078} calls $G(\boldsymbol r)$ an
$\overline{C}$-group.
Since Coxeter groups arise as special cases of this
construction, and since Coxeter studied such quotients
of braid groups in \cite{coxeter}, we call
$G(\boldsymbol r)$ a \emph{Coxeter-type quotient} of $G$.
Note that $G(\boldsymbol r)$ may depend on the chosen Wirtinger
presentation of $G$, not only on the underlying group.
In this section, let $\pi\colon G\twoheadrightarrow G(\boldsymbol r)$
denote the canonical projection. 
We use the same notation $X$ for the image of the generating set in
$G(\boldsymbol r)$, and write $x$ for both an element of the original
set and its image. Put
\[
Q(\boldsymbol r)\coloneqq
\bigcup_{g\in G(\boldsymbol r)}g^{-1}Xg
\subset G(\boldsymbol r).
\]
The inclusion
$Q(\boldsymbol r)\subset G(\boldsymbol r)$ induces a surjective
homomorphism
\[
p\colon\As(Q(\boldsymbol r))\to G(\boldsymbol r),
\quad e_q\mapsto q,
\]
since $Q(\boldsymbol r)$ contains $X$, which generates $G(\boldsymbol r)$.

\begin{thm}[Lebed \cite{MR5124078}]
\label{thm:Lebed}
With the above notation, the following assertions hold.
\begin{enumerate}
\item The canonical surjection
$\pi\colon G\twoheadrightarrow G(\boldsymbol r)$ factors as
\[
G\twoheadrightarrow\As(Q(\boldsymbol r))
\xrightarrow{p}G(\boldsymbol r).
\]

\item The kernel of $p$ is the free abelian subgroup
with basis
$\{e_{x}^{\boldsymbol r(x)}\mid x\in\conjf_f\}$.
In particular, there is a central extension of the form
\[
0\to\Z^{\oplus\conjf_f}
\to\As(Q(\boldsymbol r))
\xrightarrow{p}G(\boldsymbol r)\to1.
\]

\item
$p$ induces an isomorphism 
$[\As(Q(\boldsymbol r)),\As(Q(\boldsymbol r))]
\xrightarrow{\cong}[G(\boldsymbol r),G(\boldsymbol r)]$.
\end{enumerate}
\end{thm}

Theorem~\ref{thm:Lebed} considerably generalizes
the results of Akita--Hasegawa--Tanno
\cite{MR4447657}*{Theorems~3.4, 4.1, and 7.1}
on the associated groups of quandles.

\begin{thm}
\label{thm:Lebed-application}
Let $\partial\colon C\to G(\boldsymbol r)$ be the free
crossed module with basis $\{c_x\}_{x\in\mathscr C}$
determined by $\partial(c_x)=x$, and put
$
K\coloneqq
\Ker(\partial_{\Ab}\colon C_{\Ab}\to G(\boldsymbol r)_{\Ab})$.
Then $K$ is a free abelian group with basis
$
\{(c_x\bmod[C,C])^{\boldsymbol r(x)}
\mid x\in\mathscr C_f\}$.
Moreover, the pushout of the central extension
\[
0\to\Ker\partial\to C
\xrightarrow{\partial}G(\boldsymbol r)\to1
\]
along the canonical surjection
$q\colon\Ker\partial\twoheadrightarrow K$
is the central extension
\[
0\to K\to\As(Q(\boldsymbol r))
\xrightarrow{p}G(\boldsymbol r)\to1.
\]
\end{thm}

\begin{proof}
Since $\mathscr C$ normally generates $G(\boldsymbol r)$,
$\partial$ is surjective.
Put $\bar c_x\coloneqq c_x\bmod[C,C]$ for
$x\in\mathscr C$.
By Theorem~\ref{thm:Ratcliffe-free},
$C_{\Ab}$ is a free abelian group with basis
$\{\bar c_x\}_{x\in\mathscr C}$.
Moreover, with the convention $\mathbb Z/\infty=\mathbb Z$,
we have
\[
G(\boldsymbol r)_{\Ab}\cong
\bigoplus_{x\in\mathscr C}\mathbb Z/\boldsymbol r(x),
\]
and $\partial_{\Ab}$ sends $\bar c_x$ to the
canonical generator of the $x$-th summand.
Hence $K$ is free abelian with basis
\[
\{\bar c_x^{\boldsymbol r(x)}
\mid x\in\mathscr C_f\}.
\]
It remains to check the conditions of
Theorem~\ref{thm:quandle-criterion}.
Since $\partial$ is surjective, the first condition
reduces to the bijectivity of
\[
\mathscr C\to\Orb(Q(\boldsymbol r)),
\quad x\mapsto[x].
\]
This follows from the definition of $Q(\boldsymbol r)$
and the fact that distinct elements of $\mathscr C$
have nonzero images in distinct summands of
$G(\boldsymbol r)_{\Ab}$.
The second condition follows from
Theorem~\ref{thm:Lebed}(3).
Thus Theorem~\ref{thm:quandle-criterion}
gives the asserted identification of the pushout.
\end{proof}

\subsection{Coxeter-type quotients of braid groups}

Finally, we apply the main results of this paper to braid groups.
Let $B_n$ ($n\geq 3$) be the braid group on $n$ strands.
It has the standard presentation with generators
$\sigma_i$ ($1\leq i\leq n-1$) and relations
\begin{equation}\label{eq:braid-relation}
\begin{aligned}
\sigma_i\sigma_j\sigma_i
&=\sigma_j\sigma_i\sigma_j
&&(|i-j|=1),\\
\sigma_i\sigma_j
&=\sigma_j\sigma_i
&&(|i-j|\geq2).
\end{aligned}
\end{equation}
The presentation \eqref{eq:braid-relation} can be
rewritten as a Wirtinger presentation with the same
generators. Indeed, the defining relations are
equivalent to the following conjugacy relations:
\[
\begin{aligned}
\sigma_i \sigma_j \sigma_i = \sigma_j \sigma_i \sigma_j \ &\Longleftrightarrow \
(\sigma_j \sigma_i)^{-1} \sigma_i (\sigma_j \sigma_i)=\sigma_j, \\
\sigma_i\sigma_j=\sigma_j\sigma_i \ &\Longleftrightarrow \ \sigma_j^{-1} \sigma_i \sigma_j = \sigma_i.
\end{aligned}
\]
Since all generators are mutually conjugate, we may set $\mathscr C=\{\sigma_1\}$.
For an integer $r\geq2$, let $B_n(r)$ denote the
Coxeter-type quotient of $B_n$ associated with the
above Wirtinger presentation and the constant exponent $r$.
Namely, 
\[
B_n(r)\coloneqq
B_n/\langle\!\langle\sigma_1^r,\ldots,\sigma_{n-1}^r\rangle\!\rangle
=B_n/\langle\!\langle\sigma_1^r\rangle\!\rangle.
\]
If $r=2$ then $B_n(2)$ coincides with the symmetric group of $n$ letters $\mathfrak{S}_n$.
The groups $B_n(r)$ were studied by Coxeter \cite{coxeter} in detail.
Among other things, he proved that $B_n(r)$  is finite if and only if $r=2$ or
$(n,r)=(3, 3), (3, 4), (4, 3), (3, 5), (5, 3)$.
It is easy to see that 
\[H_1(B_n(r))\cong\Z/r.\]
The first author computed $H_2(B_n(r))$ in \cite{akita-braid-quotient}.
If $n=3$ then $H_2(B_3(r))=0$ for all $r$. If $n\geq 4$ then
\begin{equation}\label{eq:2nd-homology-braid-quotients}
H_{2}(B_{n}(r))\cong\begin{cases}
\Z/2 & \text{if $r$ is even}, \\
0 & \text{if $r$ is odd}.
\end{cases}
\end{equation}
Denote the image of $\sigma_i$ in $B_n(r)$ by the same symbol $\sigma_i$, and
let
\[
Q_n(r)\coloneqq
\bigcup_{g\in B_n(r)}
g^{-1}\{\sigma_1,\ldots,\sigma_{n-1}\}g
\]
be the associated conjugation quandle, let $\As(Q_n(r))$ be its associated group,
and put $e_i\coloneqq e_{\sigma_i}$ for simplicity.
If $r=2$ then $Q_n(2)$ coincides with the set of transpositions on $n$ letters.
Let 
\[
p\colon\As(Q_n(r))\to B_n(r), \quad e_i\mapsto\sigma_i
\] 
be the canonical surjection.
Then the canonical surjection $B_n\to B_n(r)$ factors as a sequence of surjections
\[
B_n\to \As(Q_n(r))\xrightarrow{p} B_n(r), \quad \sigma_i\mapsto e_i\to\sigma_i.
\]
By Theorem \ref{thm:Lebed-application}, the canonical surjection $p\colon\As(Q_n(r))\to B_n(r)$
fits into the central extension
\begin{equation}\label{eq:cent-ext-AsQ_n(r)}
0\to\Z\to\As(Q_n(r))\xrightarrow{p} B_n(r)\to 1,
\end{equation}
where $\Z$ is generated by $e_{1}^r$.
If $r=2$ then the central extension \eqref{eq:cent-ext-AsQ_n(r)} is the unique
nontrivial central extension of $B_n(r)=\mathfrak{S}_n$ by $\Z$
(see Akita \cite{MR4175808}*{Corollary 4.6}).

Now let $\partial\colon C_n(r)\to B_n(r)$ be the free crossed module
with singleton basis $\{c\}$ determined by $\partial\colon c\mapsto \sigma_1$.
Since 
$
K\coloneqq\Ker(\partial_\Ab\colon C_n(r)_\Ab\to B_n(r)_\Ab)\cong\Z
$ 
is the infinite cyclic group generated by $c^r\bmod  [C_n(r),C_n(r)]$, 
$\partial$ fits into the central extension
\begin{equation}\label{eq:central-freeCM-braid}
0\to H_2(B_n(r))\oplus\Z\to C_n(r)\xrightarrow{\partial} B_n(r)\to 1.
\end{equation}
If $n=3$ or $r$ is odd, then $H_2(B_n(r))=0$. 
Consequently, the central extension can be identified with \eqref{eq:cent-ext-AsQ_n(r)}.

Now suppose that $n\geq 4$ and $r$ is even.
By \eqref{eq:2nd-homology-braid-quotients},
$H_2(B_n(r))\cong\Z/2$.
Let $q\colon\Ker\partial\to K$ be the canonical surjection,
and let $\rho\colon\Ker\partial\to H_2(B_n(r))$ be a
retraction of the connecting homomorphism
$\delta\colon H_2(B_n(r))\to\Ker\partial$.
We identify these homomorphisms with the following maps:
\[
H_2(B_n(r))\xleftarrow{\rho} H_2(B_n(r))\oplus\Z \xrightarrow{q} \Z.
\]
Let $E_n(r)$ be the pushout along $\rho$.
With this notation, the pushouts of
\eqref{eq:central-freeCM-braid} along $\rho$ and $q$
are summarized in the following commutative diagram.
\[
\begin{tikzcd}[ampersand replacement=\&]
0 \arrow[r] \& H_2(B_n(r)) \arrow[r] \& E_n(r) \arrow[r]  \& B_n(r) \arrow[r] \arrow[d, equals] \& 1 \\
0 \arrow[r] \& H_{2}(B_n(r))\oplus\Z \arrow[r] \arrow[u, two heads,"\rho"] \arrow[d, two heads,"q"'] \& C_n(r) \arrow[u, two heads]\arrow[r,"\partial"] \arrow[d, two heads] \& B_n(r) \arrow[r] \arrow[d, equals] \& 1 \\
0 \arrow[r] \& \Z \arrow[r]                          \& \As(Q_n(r)) \arrow[r,"p"]          \& B_n(r) \arrow[r]                       \& 1
\end{tikzcd}
\]
The top row is a Schur cover of $B_n(r)$,
and the bottom row is precisely the central extension
\eqref{eq:cent-ext-AsQ_n(r)}.
For $n\geq 4$ and even $r$, we have
\[
\Ext^1_{\mathbb Z}(H_1(B_n(r)),H_2(B_n(r)))
\cong
\Ext^1_{\mathbb Z}(\mathbb Z/r,\mathbb Z/2)
\cong \mathbb Z/2.
\]
Hence the set of equivalence classes of Schur covers
of $B_n(r)$ has exactly two elements.

\section*{Acknowledgement}
The first author was partially supported by JSPS KAKENHI Grant Number 24K06727.

\section*{Tool Use}
OpenAI's ChatGPT (GPT-5.6 and GPT-6.2) was used
during the preparation and revision of this paper for
English translation of portions of the manuscript,
English-language editing, \LaTeX\ assistance,
checking bibliographic information, and suggestions
concerning the presentation of results and the
clarity and correctness of mathematical arguments.
The authors independently checked the relevant
suggestions and verified all mathematical content.

\end{document}